\documentclass[12pt, a4paper, reqno]{amsart}

\usepackage{amsmath}
\usepackage{amssymb}
\usepackage{amsthm}
\usepackage{colonequals}
\usepackage{mathtools}
\usepackage{fullpage}
\usepackage{tikz-cd}
\usepackage{svg}
\usepackage[hyphens]{url}
\usepackage{etoolbox}
\usepackage{biblatex}
\usepackage{bm}
\usepackage[font=small]{caption}
\usepackage{tabularx}
\usepackage{booktabs}
\usepackage{wrapfig}
\usepackage{graphicx}
\usepackage[hidelinks]{hyperref}

\makeatletter
\patchcmd{\@settitle}{\baselineskip14\p@\relax}{\Large}{}{}
\patchcmd{\@settitle}{\uppercasenonmath\@title}{}{}{}
\patchcmd{\@setauthors}{\footnotesize}{\normalsize}{}{}
\patchcmd{\@setauthors}{\MakeUppercase{\authors}}{\authors}{}{}
\patchcmd{\maketitle}{\uppercasenonmath\shorttitle}{}{}{}
\patchcmd{\maketitle}{\@nx\MakeUppercase{\the\toks@}}{\the\toks@}{}{}
\patchcmd{\section}{\scshape}{\bfseries}{}{}
\makeatother

\author{Finn Rudolph}
\address{Department of Mathematics, Massachusetts Institute of Technology}
\email{finnrd@mit.edu}

\date{\today}
\title{
    Quasisymmetric MHD equilibria with nested flux surfaces are axisymmetric
}

\ExplSyntaxOn
\NewDocumentCommand{\displayurl}{m}{
    \tl_set:Nn \l_tmpa_tl {#1}
    \regex_replace_once:nnN { \A https:// } {} \l_tmpa_tl
    \exp_args:NV \nolinkurl \l_tmpa_tl
}
\ExplSyntaxOff
\DeclareFieldFormat{url}{%
    \mkbibacro{URL}\addcolon\space
    \href{#1}{\displayurl{#1}}}

\newcommand{\Z}{\mathbb{Z}}
\newcommand{\Q}{\mathbb{Q}}
\newcommand{\R}{\mathbb{R}}

\newcommand{\del}{\partial}

\DeclarePairedDelimiter{\paren}{\lparen}{\rparen}

\DeclarePairedDelimiter{\abs}{\lvert}{\rvert}

\newcommand{\eps}{\varepsilon}

\newtheorem{theorem}{Theorem}
\newtheorem*{theorem*}{Theorem}

\newtheorem{openproblem}{Open Problem}
\newtheorem{lemma}{Lemma}
\newtheorem*{lemma*}{Lemma}
\newtheorem*{claim*}{Claim}

\theoremstyle{definition}
\newtheorem{definition}{Definition}
\theoremstyle{remark}

\newtheorem*{remark*}{Remark}

\newcommand{\pt}{{\bm x}}
\newcommand{\B}{{\bm B}}
\newcommand{\wit}{{\bm u}}

\newcommand{\tor}{{\mathbb T^2}}
\newcommand{\qsang}{{\alpha}}

\newcommand{\vf}{{\bm W}}

\begin{document}

\maketitle

I give an overview of a proof that every smooth, quasisymmetric, nowhere vanishing MHD 
equilibrium with nested flux surfaces is axisymmetric. I also present a solution to
the third-order system of Taylor coefficients for quasisymmetric near-axis expansions.
This system is overdetermined, which led Garren and Boozer (1991) to conclude that
exact quasisymmetric, non-axisymmetric MHD equilibria do not exist.

The Lean formalization is available at
\href{https://github.com/finn-rudolph/quasisymmetry-lean}{\nolinkurl{github.com/finn-rudolph/quasisymmetry-lean}}.
All proofs and the Lean code were written by AI. This document was written entirely
by me (figures were created using AI).

\section{Introduction}

Throughout, smooth means $C^\infty$, and analytic means real-analytic.
Let $S^1$ be the circle and $D^2$ the open unit disk.
We denote by $U \subset \R^3$ a solid torus (the image of a smooth embedding
$S^1 \times D^2 \to \R^3$). The ideal MHD equilibrium equations on $U$ are
\begin{align}
	(\nabla \times \B) \times \B = \nabla p, \quad \nabla \cdot \B = 0
	\qquad \text{in $U$,}
	\label{eq:mhd}
\end{align}
where $\B$ is the magnetic field and $p$ is pressure.
Grad conjectured that apart from certain symmetric configurations, there are no smooth
families of solutions to (\ref{eq:mhd}) if the level sets of $p$ form nested toroidal
surfaces \cite{gra67,gra85}.
In fall 2026, several counterexamples to this conjecture were discovered.
Gómez-Serrano et al. proved the existence of smooth, non-axisymmetric solutions with nested
flux surfaces, and Landreman described two explicit families \cite{gom26,lan26}.
Later, explicit examples without stellarator symmetry and examples with $\nabla \times \B = 0$
were discovered, too \cite{is26,lop26,sen26}.

A natural question is now whether there are any quasisymmetric solutions of (\ref{eq:mhd})
that are not axisymmetric. Several arguments have suggested that this is not the case:
Garren and Boozer showed that the system of Taylor coefficients in an expansion around
the magnetic axis becomes overdetermined at third order \cite{gb91}.
Plunk and Helander found that, to first order in the deviation from axisymmetry,
quasi-axisymmetric deformations of an axisymmetric vacuum field preserve axisymmetry
\cite[Appendix F]{ph18}.

While I was preparing this overview, Zhang and Li posted two preprints stating results
similar to Theorem \ref{thm:main} below \cite{zh26, he26}.
The results stated here have been obtained independently. 
Both works assume the existence of a smooth global quasisymmetry field, while we formulate
quasisymmetry on each flux surface independently using Boozer angles.

\section{The main result}
\label{sec:result}

The magnetic axis $\Gamma \subset U$ is a closed field line of $\B$. The terms used in the following theorem are
defined precisely below.

\begin{theorem}
	\label{thm:main}
	Let $\B \in C^\infty(U; \R^3)$ and $p \in C^\infty(U)$ solve the ideal MHD equilibrium equations.
	If $\B$ has nested flux surfaces, vanishes nowhere and is quasisymmetric, then $\Gamma$ is a circle and the
	rotation around its center preserves $\B$ and every flux surface.
\end{theorem}

A \emph{regular flux surface label} is a bounded, smooth function $s : U \setminus \Gamma \to (0, \infty)$
such that
\begin{enumerate}
	\item $\B \cdot \nabla s = 0$ in $U \setminus \Gamma$,
	\item $\nabla s \ne 0$ in $U \setminus \Gamma$,
	\item every level set of $s$ is an embedded torus surrounding $\Gamma$,
	\item these tori shrink to $\Gamma$ as $s \to 0$.
\end{enumerate}
We say that $\B$ has \emph{nested flux surfaces} if there exists a regular flux surface label for $\B$.
Neither the toroidal flux nor the pressure is required to be a regular flux surface label.
In particular, either may be constant on an interval of flux surfaces.

Let $S_s$ be a flux surface and define the 1-forms
\begin{align*}
	\beta \coloneqq \B \cdot d\pt \, |_{S_s} \qquad
	\gamma \coloneq \frac{\nabla s \times \B}{\abs{\nabla s}^2} \cdot d\pt \, |_{S_s} \,.
\end{align*}

\begin{definition}[Boozer angles]
	\label{def:boozer}
	A $C^1$-diffeomorphism $(\vartheta, \varphi) : S_s \to \tor$ is a system of Boozer angles
	on $S_s$ if
	\begin{align*}
		\beta  & = I \, d\vartheta + G \, d\varphi \\
		\gamma & = O \, d\varphi - R \, d\vartheta
	\end{align*}
	for some constants $I, G, O, R \in \R$.
\end{definition}

This definition of Boozer angles works entirely on a single flux surface, no smooth
dependence of the four coefficients on $s$ is assumed. The classical definition is recovered
if $R = 1, \, O = \iota$ and $s = \psi$, the toroidal flux divided by $2\pi$. 
The covariant representation $\B(\psi, \vartheta, \varphi)
	= I(\psi)\nabla \vartheta + G(\psi)\nabla \varphi + K(\psi, \vartheta, \varphi) \nabla \psi$
gives the formula for $\beta$.
Using the
contravariant representation $\B = \nabla \psi \times \nabla \vartheta - \iota \nabla \psi \times \nabla \varphi$
and the triple product identity gives the formula for $\gamma$:
\begin{align*}
	\frac{\nabla \psi \times \B}{|\nabla \psi|^2} \cdot d\pt \, \bigg|_{S_s}
	= -d\vartheta + \iota \, d \varphi \,.
\end{align*}

\begin{definition}[Quasisymmetry]
	\label{def:quasisymmetry}
	Assume that $(\vartheta, \varphi)$ are Boozer angles on $S_s$. The field $\B$ is \emph{quasisymmetric}
	on $S_s$ if there are coprime integers $M, N$ and a smooth, $2\pi$-periodic function $b$
	such that
	\begin{align*}
		|\B(s, \vartheta, \varphi)| = b(M\vartheta - N\varphi) \quad \text{on $S_s$.}
	\end{align*}
	We say $\B$ is quasisymmetric on $U$ if $\B$ is quasisymmetric on every flux surface.
\end{definition}

The definition works entirely on a single flux surface, too.
$M, N$ and the Boozer angles may be chosen independently on each flux surface.
Even isodynamic surfaces are allowed, on which the helicity is undetermined.
In Definitions \ref{def:boozer} and \ref{def:quasisymmetry}, $\vartheta$ and $\varphi$ have symmetric roles.
To distinguish toroidal and poloidal directions, we adopt the convention that $\vartheta$ increases along meridians of $S_s$
and $\varphi$ along longitudes of $S_s$, and curves of constant $\vartheta$ have zero linking number with the magnetic
axis.

The case $M = 0$ (quasi-poloidal symmetry) can be excluded by a simple, previously known argument
\cite[p.~26]{lan11}.
By force balance, $\nabla_\perp |\B| = \kappa|\B| \bm n$ on the magnetic axis. Since the curvature cannot vanish everywhere
on a closed axis, $|\B|$ necessarily has some poloidal variation near $\Gamma$.

\section{The proof}

I have not personally checked the complete proof. The following is what I understand from
discussions with agents and skimming some of the agents' results. In §\ref{sec:overview},
I give a high-level overview of the argument. In §\ref{sec:third-order-qs}, I discuss
a solution to the third-order system of Taylor coefficients of quasisymmetric MHD 
equilibria. This system is overdetermined, which led Garren and Boozer to conclude
that quasihelically symmetric equilibria do not exist \cite{gb91}. The example shows
that counting equations alone does not suffice for this conclusion.

\subsection{Overview}
\label{sec:overview}

A writeup of the agents' notes is estimated to be around 290 pages. In addition,
the proof relies on computer-generated certificates.\footnote{
	A ``certificate'' is, in
	the broadest sense, a file proving a statement about an explicit system of equations.
	One common type is a ``Nullstellensatz certificate'': Given a system of polynomial equations
	$f_1 = \cdots = f_n = 0$, it contains polynomials $g_1, \dots, g_n$ such that $\sum_i g_i f_i = 1$,
	which shows that the system has no solutions.
}

\emph{Step 1: The magnetic axis is a circle.}
Estimates put Step 1 at roughly 200 pages, and most of the algebraic certificates enter here.
Let $B_0$ be the magnetic field strength on $\Gamma$.
The strategy is to show that the compatibility conditions at some order in $r = \sqrt{2\psi/B_0}$
force the curvature and torsion to be constant. This is much in the spirit of Garren
and Boozer \cite{gb91}. However, considering the third-order equations is not sufficient.
Even at fourth order, there are local solutions with nonconstant curvature.
Since the proof works locally on a small arc of the axis, it cannot rule out noncircular
axes at fourth order.
Only at fifth order, local considerations force the curvature and torsion to be constant.
Table \ref{tab:compatibility} summarizes what kinds of solutions for the equations of
the axis are possible at different orders.

\begin{table}[htbp]
	\centering
	\begin{tabularx}{0.84\linewidth}{@{}l|X@{}}
		$r^3 \;$ &
		One excess equation. There exist closed, embedded, nonplanar magnetic axes
		satisfying all compatibility conditions.\vspace{0.4em} \\
		$r^4$    & Four excess equations.
		There still exist local solutions with nonconstant
		curvature. It is unknown whether these solutions admit a closed
		magnetic axis.\vspace{0.4em}                           \\
		$r^5$    & Eight excess equations.
		Curvature and torsion must be constant, so every closed magnetic
		axis is a circle.
	\end{tabularx}
	\caption{Allowed axes by the quasisymmetry compatibility conditions at
		certain orders in $r$.}
	\label{tab:compatibility}
\end{table}

A major difficulty was analyzing the compatibility conditions at \emph{all}
parameter choices.
Several approaches could exclude noncircular axes for generic parameters, but failed
to rule out solutions on a lower-dimensional exceptional subset of the parameter space.
The example in §\ref{sec:third-order-qs} illustrates exactly this issue of
solutions at exceptional parameter choices.
It was finally overcome by a quite interesting technique: Studying the complex poles of
curvature.\footnote{
	Unfortunately, I did not have time to expand on this technique here, which seems
	to lie at the heart of the proof. Li and Zhang also use it \cite{he26,zh26}.
}

\emph{Step 2: Axisymmetry in a neighborhood of the axis.}
Knowing that the magnetic axis is a circle,
the idea is now to compare the \emph{symmetry field} of $\B$ with a vector field generating rotations
around the circle.
More background on the symmetry field definition of quasisymmetry is given in \cite{bur19, rod20}.
Let $e_\vartheta \coloneqq \del\pt/\del\vartheta$,
$e_\varphi \coloneqq \del \pt/\del \varphi$. The symmetry field of $\B$ is\footnote{
	Definitions \ref{def:boozer} and \ref{def:quasisymmetry} work on each surface independently,
    so a priori $\wit$ is only a tangent vector field on each $S_s$. It is only determined up 
	to sign and not determined at all on isodynamic flux surfaces.
	It is a nontrivial result of the proof that there is a consistent global choice of $\wit$,
	which is smooth on all of $U$.
}
\begin{align*}
	\wit \coloneqq Ne_\vartheta + M e_\varphi \,.
\end{align*}
Important properties of $\wit$ are
\begin{align}
	[\wit, \B] = (\wit \cdot \nabla)\B - (\B \cdot \nabla)\wit = 0, \qquad
	\nabla \cdot \wit = 0, \qquad
	\wit \cdot \B = NI + MG \,.
	\label{eq:u-properties}
\end{align}

Let $\bm v$ be a vector field generating a rigid rotation that agrees with $\bm u$ on $\Gamma$.
We look at the difference $\wit - \bm v$ and expand it in $r$.
Using the constraints from quasisymmetry and the circular geometry of the axis, one can show that
$\wit$ and $\bm v$ must agree to every order in $r$. However, since we only assumed that $\B$ is $C^\infty$, but not
necessarily analytic, we cannot conclude $\wit = \bm v$ in a neighborhood of $\Gamma$.
To overcome this, a unique continuation principle for elliptic operators is used: If $f$
is a smooth, possibly vector-valued function and
\begin{align*}
	|\Delta f| \leq C(|f| + |\nabla f|)
\end{align*}
in a connected open set, and $f$ vanishes to infinite order at a single point, then $f = 0$
(see Theorem 17.2.6 in \cite{hor07}).

\emph{Step 3: Extension of axisymmetry through all of $U$.}
Suppose there was a ``last'' flux surface $S_{s_*}$ up to which $\wit = \bm v$. Two mechanisms allow us to prove that
$\wit = \bm v$ on an interval of flux surfaces beyond the (hypothetical) last one: Unique continuation
and the analyticity of field lines.

Since $\wit = \bm v$ for all $s \le s_*$, the difference $\wit - \bm v$ vanishes
to infinite order on $S_{s_*}$. Let $F = |\B|^2$.
Thus unique continuation gives $\wit - \bm v = 0$ in a neighborhood, but it requires
$(\B \times \nabla F)\cdot \nabla s \ne 0$, which fails at every minimum and maximum of the field strength.
However, if the triple product is nonzero at one point\footnote{
	If $(\B \times \nabla F)\cdot \nabla s = 0$ on the entire surface, a different argument is needed.
}, we get $\wit = \bm v$ on a patch of each flux surface $S_s$ for $s \in (s_*, s_* + \eps)$ for some $\eps > 0$.
Fix some $\tilde s \in (s_*, s_* + \eps)$. Via the following fact, we actually get
equality on a whole strip $\Sigma \subset S_{\tilde s}$ around an orbit of $\wit$.

\begin{lemma*}
	$(\B \times \nabla F)\cdot \nabla s$ is constant along orbits of $\wit$.
\end{lemma*}

\begin{proof}
	Since $\wit \cdot \nabla F = 0$ and $\wit \cdot \nabla s = 0$, we have $\nabla F \times \nabla s = c\wit$
	for some $c \in C^\infty(U\setminus \Gamma)$. Now
	\begin{align*}
		0 = \nabla \cdot (\nabla F \times \nabla s) = \nabla \cdot (c\wit) = \nabla c \cdot \wit \,,
	\end{align*}
	since $\nabla \cdot \wit = 0$. Thus $c$ is constant along orbits of $\wit$. Furthermore,
	\begin{align*}
		(\B \times \nabla F) \cdot \nabla s
		= \B \cdot (\nabla F \times \nabla s)
		= c\, \B \cdot \wit
		= c\,(NI + MG) \,.
	\end{align*}
	Since $NI + MG$ is constant along orbits of $\wit$, the claim follows.
\end{proof}

\begin{figure}
	\begin{tikzpicture}
		\node[anchor=south west, inner sep=0pt] (surface) at (0,0)
		{\includegraphics[width=.65\linewidth]{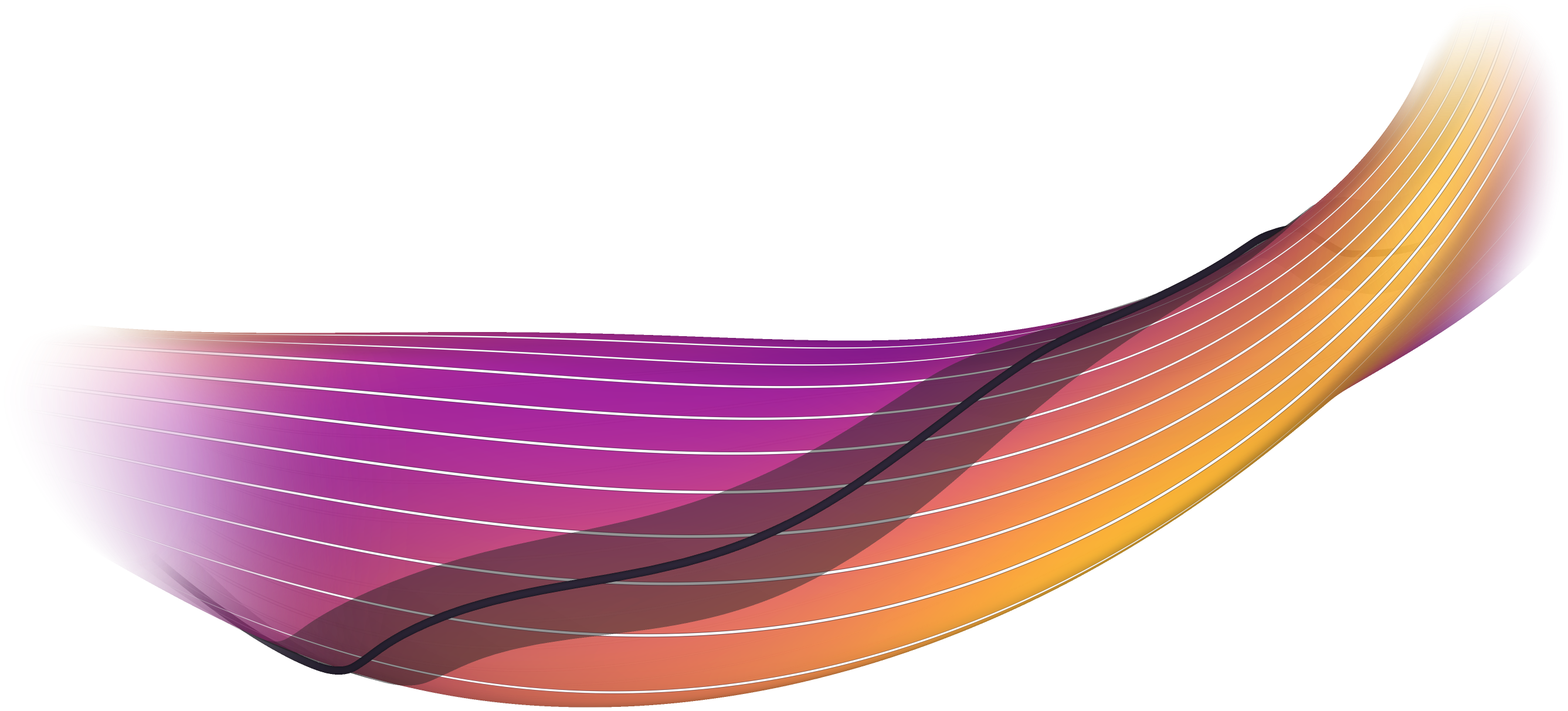}};
		\begin{scope}[x={(surface.south east)}, y={(surface.north west)},
				font=\small, every node/.style={inner sep=3pt}]
			\node (strip) at (.345,.71) {strip $\Sigma$};
			\node (orbit) at (.610,.81) {orbit of $\bm u$};
			\node (lines) at (.890,.14) {field lines of $\bm B$};
			\draw[line width=.4pt] (strip) -- (.4509,.2644);
			\draw[line width=.4pt] (orbit) -- (.6711,.5145);
			\draw[line width=.4pt] (lines) -- (.8256,.4769);
		\end{scope}
	\end{tikzpicture}

	\caption{
		That the magnetic field lines cross the strip $\Sigma$ allows us to
		extend the equality $\wit = \bm v$ to the whole flux surface.
	}
	\label{fig:step-3}
\end{figure}
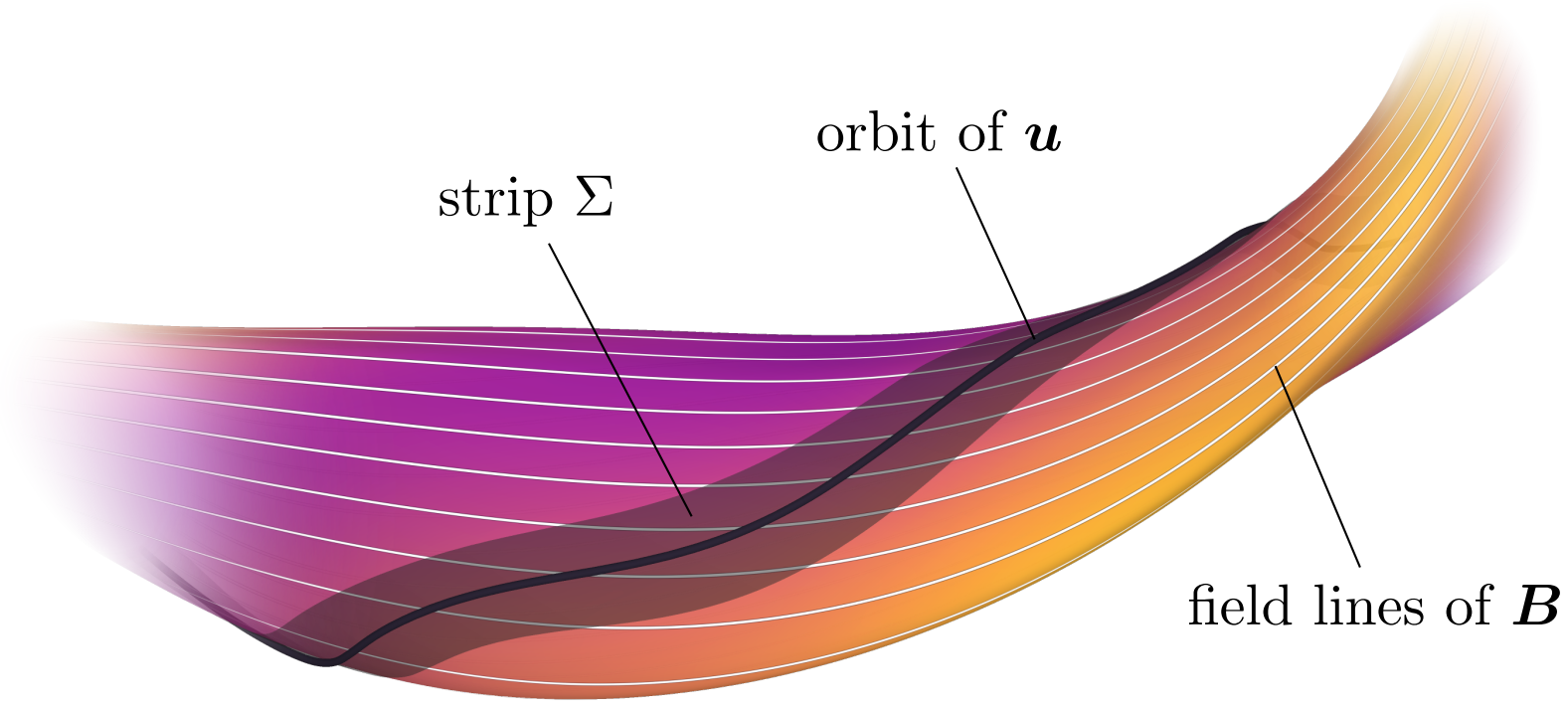

The situation is shown in Figure \ref{fig:step-3}.
Assuming that $\wit$ is not parallel to the field lines of $\B$,\footnote{
	The case when they are parallel must be handled separately.
} every field line intersects $\Sigma$. 
Next, we use a local version of a known fact about the
incompressible Euler equations \cite{shn12,cvw15}.

\begin{lemma}
	If $\B$ satisfies (\ref{eq:mhd}) on an open subset of $\R^3$, and $\Phi_t(\pt)$
	solves $\dot \Phi_t(\pt) = \B(\Phi_t(\pt))$ with initial condition $\Phi_0(\pt) = \pt$,
	then $\Phi_t$ is analytic in time.
	\label{lemma:analyticity}
\end{lemma}

Let $\Phi^\wit_\tau(\pt)$ be the flow of $\wit$ and $\Phi^{\bm v}_\tau(\pt)$ be the flow of $\bm v$. For $\pt \in \Sigma$ and sufficiently
small $t, \tau \in \R$, by $[\wit, \B] = 0$ we have
\begin{align*}
	\Phi_t(\Phi^\wit_\tau(\pt)) = \Phi^\wit_\tau(\Phi_t(\pt)) = \Phi^{\bm v}_\tau(\Phi_t(\pt)) \,.
\end{align*}
By Lemma \ref{lemma:analyticity}, the left- and right-hand sides are analytic in $t$, 
so the above equalities hold for all $t \in \R$.
By differentiating with respect to $\tau$ at $\tau = 0$, we obtain $\wit(\Phi_t(\pt)) = \bm v(\Phi_t(\pt))$
for all $t \in \R$. Hence $\wit$ and $\bm v$ agree on all of $S_{\tilde s}$.
This contradicts the maximality of $s_*$, hence $\wit = \bm v$ on all of $U$.

\subsection{Third-order quasisymmetry}
\label{sec:third-order-qs}

Let $r = \sqrt{2\psi/B_0}$, where $2\pi \psi$ is the toroidal flux of $\B$ and $B_0$ the
field strength on the magnetic axis.
Garren and Boozer observed that when constructing a quasisymmetric
magnetic field by expanding in $r$ around the magnetic axis, the system of constraints on
Taylor coefficients becomes overdetermined at third order \cite{gb91}. Nevertheless,
it has solutions. One of them is presented in this section.

The solution grew out of an attempt to prove nonexistence in the vacuum case. The Ansatz
behind it fails in vacuum and works once a pressure gradient is allowed.
I will try to give some motivation for its construction from the first-order equations.
A list of coefficients up to third order is in Appendix \ref{app:third-order} and the
code proving the existence of $A$ and $\nu$ (defined below) is available at
\href{https://github.com/finn-rudolph/third-order-qs-example}{\nolinkurl{github.com/finn-rudolph/third-order-qs-example}}.

\emph{First-order equations.}
For a detailed account of the expansion and the first-order equations, see \cite{ls19}.
If $\B$ is a quasisymmetric field of helicity $(1, N)$, the field strength has the form
\begin{align*}
	|\B|/B_0 = 1 + \overline \eta r \cos \alpha + O(r^2), \qquad
	\qsang \coloneqq \vartheta - N \varphi \,.
\end{align*}
For the example, we set $B_0 = \overline \eta = 1$. The magnetic axis is parameterized
by arclength $\ell$, and primes denote derivatives with respect to $\ell$.
Let $\bm t = \Gamma'$ be the unit tangent, $\kappa = |\bm t'|$
the curvature, $\bm n = \bm t'/\kappa$ the principal normal and $\bm b = \bm t \times \bm n$
the binormal. The evolution of these three vectors along $\Gamma$ is governed by the
Frenet equations
\begin{align*}
	\bm t' = \kappa \bm n, \qquad
	\bm n' = -\kappa \bm t + \tau \bm b, \qquad
	\bm b' = -\tau \bm n \,,
\end{align*}
where $\tau$ is torsion. We let $L$ be the length of the magnetic axis
and $\nu \coloneqq \frac{2\pi}L (\iota(0) - N)$ be the rate of change of $\alpha$
with respect to $\ell$ along a field line, to leading order in $r$.

To first order in $r$, a point $\pt$ near $\Gamma$ can
be written as $\pt(\ell, r, \qsang) = \Gamma(\ell) + r\bm\xi + O(r^2)$, where
\begin{align}
	\bm\xi = \frac{\cos \qsang}{\kappa} \bm n
	+ \kappa(\sin \qsang + \sigma \cos \qsang) \bm b \,.
	\label{eq:xi}
\end{align}
Fix $r$ and $\ell$. As $\alpha$ varies, the first-order approximation of $\pt$ traces an ellipse around
the magnetic axis. 

We choose $I_2 = 0$, where $I = I_2 r^2 + I_4 r^4 + \cdots$ is the coefficient of
$\nabla \vartheta$ in the covariant Boozer representation of $\B$ (see §\ref{sec:result}).
Then $\sigma$ satisfies the differential equation \cite[Eq.~(2.14)]{ls19}
\begin{align}
	\sigma' + \nu(1 + \sigma^2 + \kappa^{-4}) + 2\tau\kappa^{-2} = 0 \,.
	\label{eq:sigma}
\end{align}

\emph{A parallel transport Ansatz.}
Let
\begin{align*}
	P = \frac{\kappa'}{\kappa} - \nu \sigma, \qquad
	T = \tau + \frac{\nu}{\kappa^2} \,.
\end{align*}
The agent noticed that the highest-order derivatives in $\ell$ enter the
compatibility conditions for $\kappa$ and $\tau$ only through $P \del_\ell^k P + T \del_\ell^k T$
for $k \ge 2$. This led it to try the Ansatz $P = T = 0$.

This Ansatz has a geometric interpretation. Let $\Pi_\perp$ be the orthogonal
projection onto the normal plane of $\Gamma$ at $\ell$. Since
$d\qsang/d\ell = \nu$ along a field line to first order in $r$,
\begin{align}
	\Pi_\perp \frac{d\bm \xi}{d\ell}
	= \Pi_\perp(\del_\ell+\nu\del_\qsang) \bm\xi \,.
	\label{eq:dxi-dl-perp}
\end{align}
Using the Frenet equations,
\begin{align*}
	\del_\ell \bm \xi
	 & = -\frac {\kappa' \cos \qsang}{\kappa^2} \bm n
	+ \frac{\cos \qsang}{\kappa}(-\kappa \bm t + \tau \bm b)
	+ \kappa'(\sin \qsang + \sigma \cos \qsang) \bm b \\
	 & \,\quad + (\kappa\sigma' \cos \qsang) \bm b
	- \kappa \tau (\sin \qsang + \sigma \cos \qsang)\bm n \,.
\end{align*}
The partial derivative with respect to $\qsang$ is
\begin{align*}
	\del_\qsang \bm \xi
	 & = - \frac{\sin \qsang}{\kappa} \bm n + \kappa(\cos \qsang - \sigma \sin \qsang) \bm b \,.
\end{align*}
If (\ref{eq:sigma}) holds, then the previous two equations and (\ref{eq:dxi-dl-perp})
imply
\begin{align*}
	\Pi_\perp \frac{d\bm \xi}{d\ell}
	= \begin{pmatrix}
		  -P & -T \\
		  -T & P
	  \end{pmatrix} \bm\xi \,.
\end{align*}
The matrix on the right is with respect to the basis $(\bm n, \bm b)$.
Thus, setting $P = T = 0$ is equivalent to $\Pi_\perp d\bm \xi / d\ell = 0$, which is equivalent to
$d\bm \xi / d\ell$ being parallel to $\bm t$.
Geometrically speaking: The ellipses, which approximate cross sections of flux surfaces to first order
as $r \to 0$, move along $\Gamma$ by parallel transport.

The conditions $P = T = 0$ are equivalent to
\begin{align*}
	\tau = -\frac{\nu}{\kappa^2}, \qquad \sigma = \frac{\kappa'}{\nu \kappa} \,.
\end{align*}
Substituting these into (\ref{eq:sigma}) gives
\begin{align*}
	\kappa'' + \nu^2 \kappa = \frac{\nu^2}{\kappa^3} \,.
\end{align*}
We multiply by $2\kappa'$, integrate with respect to $\ell$, and
introduce a new variable $A$ to account for the constant of integration:
\begin{align*}
	(\kappa')^2 + \nu^2\kappa^2 + \frac{\nu^2}{\kappa^2} = 2\nu^2A \,.
\end{align*}
Set $h \coloneqq \kappa^2$. By the previous two equations,
\begin{align*}
	h'' + 4\nu^2(h - A)
	= 2\kappa \kappa'' + 2(\kappa')^2 + 4\nu^2 \kappa^2 - 4\nu^2 A = 0 \,.
\end{align*}
Thus $h$ is a harmonic oscillator, shifted by $A$. By choosing $\ell = 0$ at a maximum of
$h$,
\begin{align}
	\kappa^2 = A + \sqrt{A^2 - 1} \, \cos(2\nu \ell), \qquad
	\tau = -\frac{\nu}{\kappa^2} \,.
	\label{eq:kappa-tau}
\end{align}
Hence, $A$ is the mean of $\kappa^2$ and $\pi/\nu$ is its period. If curvature and torsion 
obey (\ref{eq:kappa-tau}), specifying $\nu$ and $A$ determines the shape of the curve.

In general, a curve governed by (\ref{eq:kappa-tau}) need not be closed.
However, there is a pair $(A, \nu)$ that makes it close, with
$A \approx 1.970733$ and $\nu \approx 0.821817$.
These are just approximations of the true values. That $A$ and $\nu$
exist which make the axis close exactly was proved by interval arithmetic
and the Banach fixed point theorem.\footnote{
	Despite some effort, a closed form for $A$ and $\nu$ could not be obtained.
	Experiments by agents suggest that $A$ and $\nu$ are transcendental over $\Q$
	and cannot be expressed in terms of familiar constants.
}

\emph{Extension to third order.}
Let $u = r \cos \qsang$. The magnetic field strength up to third order is
\begin{align*}
	|\B| = 1 + u + \frac{u^2} 2 + \frac{1 + A\nu^2} 4 r^2 + \frac{u^3} 6
	+ \frac{2 - 3A\nu^2 + 2\nu^2/A} {16} r^2 u + O(r^4) \,.
\end{align*}
Since $\vartheta$ and $\varphi$ enter $|\B|$ only through $u$, the field is quasisymmetric
to third order. It has helicity $(1, -3)$ and the rotational transform
and pressure expansions are
\begin{align*}
	\iota = -3/2 + 3r^2 / 8 + O(r^4), \qquad
	p = p_0 - A\nu^2 r^2/4 + O(r^4) \,.
\end{align*}
The coefficients of $\pt$ up to third order are given in Appendix \ref{app:third-order},
along with equations for $A$ and $\nu$.

In view of this example, an interesting next step would be to classify all solutions
to the third-order system.
\begin{openproblem}
	Can we classify all near-axis expansions that are quasisymmetric up to third order
	and have a closed magnetic axis? Are the first-order ellipses necessarily congruent?
\end{openproblem}

\begin{figure}[htbp]
	\centering
	\begin{tikzpicture}[inner sep=0pt,outer sep=0pt]
		\node[anchor=south west] (plot) at (0,0)
		{\includegraphics[width=0.9\linewidth]{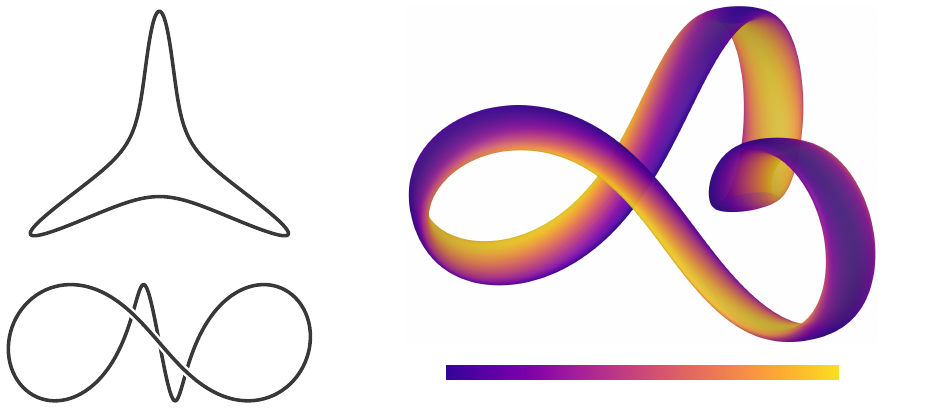}};
		\begin{scope}[x={(plot.south east)},y={(plot.north west)}]
			\node[above=5pt,font=\small] at (.170,1) {(a) Magnetic axis};
			\node[above=5pt,font=\small] at (.685,1) {(b) Flux surface};

			\definecolor{axismark}{HTML}{CC4778}
			\tikzset{axis point/.style={circle,fill=axismark,draw=white,
						line width=.58pt,minimum size=4.2pt}}
			\node[axis point] at (.307440,.437360) {};
			\node[axis point] at (.170000,.972980) {};
			\node[axis point] at (.032560,.437360) {};

			\node[axis point] at (.330807,.177500) {};
			\node[axis point] at (.170000,.177500) {};
			\node[axis point] at (.009193,.177500) {};

			\node[font=\small] at (.955,.106) {\large{$\frac{|\B|}{B_0}$}};
			\tikzset{scale label/.style={below=2pt,font=\footnotesize}}
			\draw (.475,.088)     -- ++(0,-2pt) node[scale label] {$0.911$};
			\draw (.6622815,.088) -- ++(0,-2pt) node[scale label] {$1$};
			\draw (.895,.088)     -- ++(0,-2pt) node[scale label] {$1.111$};
		\end{scope}
	\end{tikzpicture}%
	\caption{A quasisymmetric near-axis expansion through third order.
		(a) Top and side views of the magnetic axis. The three markers are
		equally spaced in arclength. (b) The surface at $r=0.10$,
		colored by $|\B|/B_0$.}
	\label{fig:third-order}
\end{figure}
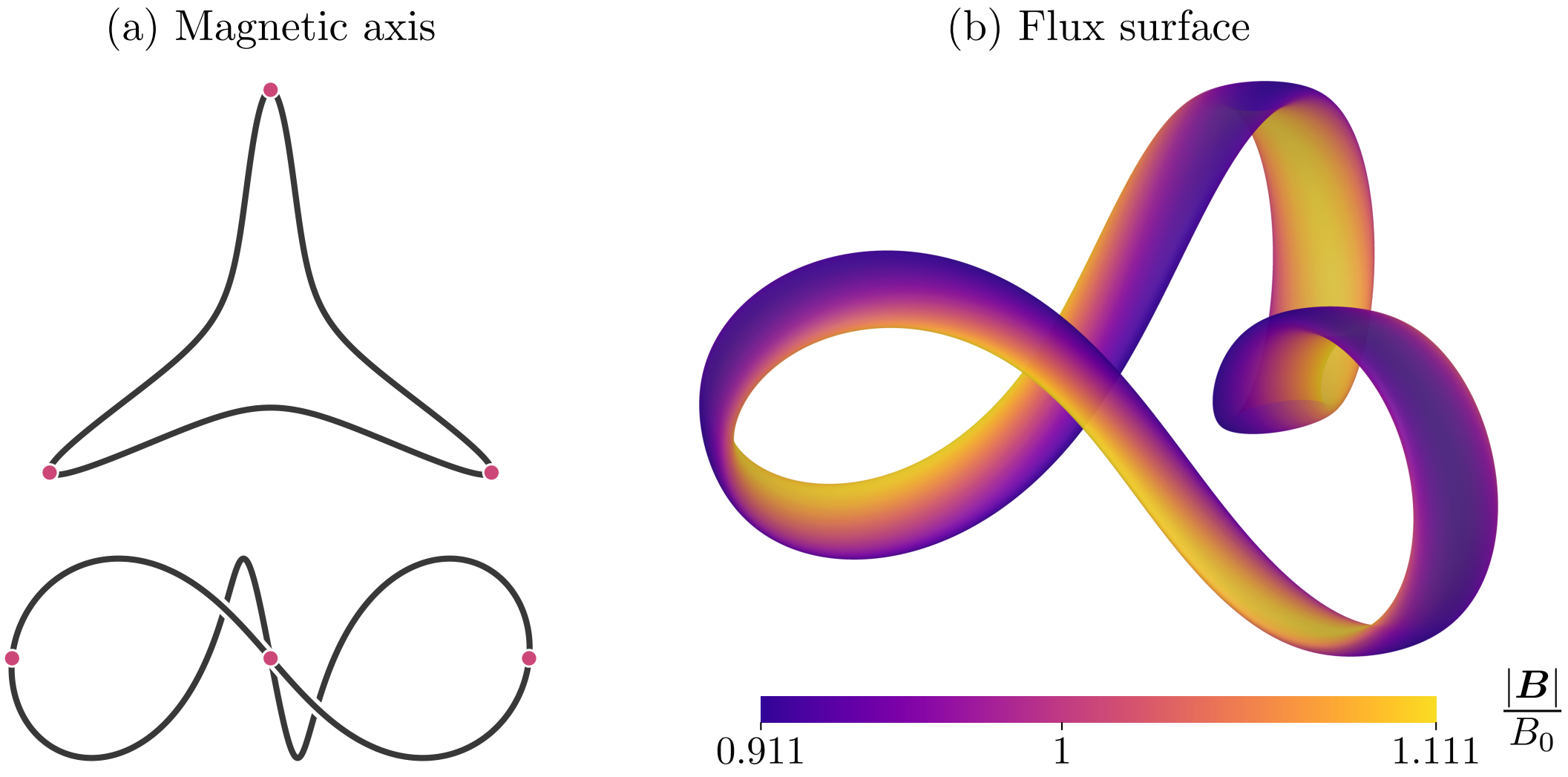

\subsection{Lean formalization}

The Lean statement of Theorem \ref{thm:main} is called \texttt{QS.Rigidity} in the repository.
The Lean statement of Lemma \ref{lemma:analyticity} is \texttt{QS.MagneticTimeAnalytic}.
Theorems \ref{thm:analytic-shell} and \ref{thm:smooth-symmetry-breaking} have not 
been formalized yet.

\medskip
\noindent
Repository link: \href{https://github.com/finn-rudolph/quasisymmetry-lean}{\nolinkurl{github.com/finn-rudolph/quasisymmetry-lean}}

\section{Smoothness vs. analyticity}

In view of Theorem \ref{thm:main}, one might wonder whether there are non-axisymmetric
MHD equilibria which are quasisymmetric or axisymmetric on an interval of flux surfaces. 
If $\B$ is assumed to be analytic, this is impossible, but it is possible for smooth 
$\B$.

\begin{theorem}
	If $\B$ is a nowhere vanishing, analytic MHD equilibrium with nested flux surfaces,
	quasisymmetry on an open interval of flux surfaces forces rotational symmetry
	throughout $U$.
	\label{thm:analytic-shell}
\end{theorem}

Interestingly, there are analytic, non-axisymmetric MHD equilibria with a \emph{single}
quasisymmetric flux surface. However, agents have neither been able to construct an analytic
example with two quasisymmetric flux surfaces, nor been able to prove that none exists.

\begin{openproblem}
	Can a nowhere vanishing, analytic, non-axisymmetric MHD equilibrium with nested flux 
	surfaces have two or more quasisymmetric flux surfaces?
\end{openproblem}

Now we turn to the smooth, non-analytic case.

\begin{theorem}
	There exists a nowhere vanishing MHD equilibrium $\B \in C^\infty(U; \R^3)$ with
	nested flux surfaces such that $\B$ is axisymmetric on $S_s \ (0 < s \le s_1)$
	for some $0 < s_1 < \sup s$, but fails to be quasisymmetric on $S_s$ for every $s > s_1$.
	\label{thm:smooth-symmetry-breaking}
\end{theorem}

The example constructed in the proof of Theorem \ref{thm:smooth-symmetry-breaking}
does not have a known closed form.
To make it a bit more concrete, we consider the Fourier series of the 
field strength.
\begin{align*}
	|\B(s, \vartheta, \varphi)| = \sum_{m, n \in \Z} B_{m,n}(s) e^{i(m\vartheta - n\varphi)}
\end{align*}
The Fourier coefficients $B_{m,n}(s)$ satisfy
\begin{enumerate}
	\item $B_{m,n} = 0$ for every $n \ne 0$ and $s \le s_1$.
	\item For every $s > s_1$, at least one coefficient with $n \ne 0$ is nonzero.
	\item For every $n \ne 0$ and $k \ge 0$, $\del_s^k B_{m,n}(s_1) = 0$.
\end{enumerate}
For every $m,n$, the Taylor series of $B_{m,n}(s)$ actually converges in a neighborhood of 
$s_1$, but to a different solution. This other solution is axisymmetric throughout $U$.
Thus, even a complete knowledge of the Taylor coefficients on a flux surface
does not determine the field uniquely farther out, which suggests that
the unique continuation arguments in Steps 2 and 3 of §\ref{sec:overview} are needed.

The example deserves some qualification, since it has several special features: 
Its core around the magnetic axis is vacuum with zero rotational transform, 
followed by an interval of flux surfaces with $\iota'(s) > 0$. Then, there is an interval with
constant rational rotational transform, where $s_1$ lies.
Whether this symmetry breaking phenomenon can happen on a surface with nonzero magnetic
shear is an open question. The agent who discovered the example proved that it is impossible
if the pressure is constant for $s > s_1$.

\begin{openproblem}
	Let $s_1 > 0$. If a smooth MHD equilibrium with nested flux surfaces is axisymmetric 
	for $s \le s_1$ and $\iota'(s_1) \ne 0$, must it be axisymmetric in a neighborhood of $S_{s_1}$?
\end{openproblem}

\begin{remark*}
	The discussion here does not make any claims about how well a solution can be approximated
	by its Taylor series. Expansions in the direction across flux surfaces can be very effective to 
	approximate MHD equilibria. The point is rather to illustrate a limitation 
	of which solutions a Taylor series can ``see''. When exploring the space of all possible
	smooth solutions, starting from a Tyler expansion might miss entire families.
\end{remark*}

As mentioned in Lemma \ref{lemma:analyticity}, if $\dot\Phi_t=\B(\Phi_t)$, then
$t \mapsto \Phi_t(\pt)$ is analytic in $t$. If $\B$ is quasisymmetric, the field strength
along a trajectory of $\Phi_t$ can be written as
\begin{align}
	|\B(\Phi_t(\pt))| = b(\alpha_0 + (M\iota - N)\varphi(t)) \,.
	\label{eq:Phi-b}
\end{align}
Since $|\B(\Phi_t(\pt))| = |\del_t \Phi_t(\pt)|$, the left-hand side of the above equation
is analytic in $t$. Furthermore, $\varphi(t)$ is analytic since 
\begin{align*}
	\varphi'(t) = \frac{|\B(\Phi_t(\pt))|^2}{G + \iota I} \,.
\end{align*}
This implies that the argument of $b$ is analytic and, provided that $M\iota - N\ne 0$,
its derivative in $t$ is nowhere zero.
By the inverse function theorem, an analytic function with a nonzero derivative at
a point has a local analytic inverse. Hence $b$ is analytic.

Thus, regularity guarantees for solutions of (\ref{eq:mhd}) behave in a very anisotropic way.
As shown above, this kind of regularity result cannot be expected in the direction across
flux surfaces.

\printbibliography

\newpage
\appendix

\section{Formulas for the third-order example}
\label{app:third-order}

\emph{Constants and conventions from §\ref{sec:third-order-qs}.}
\begin{gather*}
	B_0 = \overline\eta = 1, \qquad r^2 = 2\psi, \qquad I_2 = 0, \qquad
	\qsang = \vartheta - N\varphi, \qquad \ell = \frac L {2\pi} \varphi
\end{gather*}

\emph{Closure of the axis.}
The formulas for $\kappa$ and $\tau$ derived in §\ref{sec:third-order-qs} are
\begin{align}
	\kappa^2 = A + \sqrt{A^2 - 1}\,\cos(2\nu\ell), \qquad \tau = -\frac \nu {\kappa^2} \,.
	\label{eq:kappa-tau2}
\end{align}

\begin{wrapfigure}{r}{0.4\textwidth}
	\centering
	\begin{tikzpicture}[x=1bp,y=1bp,inner sep=1.5pt,font=\small]
		\node[inner sep=0pt,anchor=south west] at (-76.5,-43.18)
		{\includegraphics[trim=0bp 80bp 297bp 0bp,clip]{figures/third-order.pdf}};
		\definecolor{normalcolor}{HTML}{661E9B}
		\definecolor{pointcolor}{HTML}{CC4778}
		\draw[normalcolor,densely dashed] (-75,43.301) node[above] {$\mathcal N_0$}
		-- (75,-43.301);
		\draw[normalcolor,densely dashed] (-75,-43.301)
		-- (75,43.301) node[above] {$\mathcal N_d$};
		\draw[normalcolor] (5.63,-3.25) arc[start angle=-30,end angle=30,radius=6.5bp];
		\node[normalcolor,font=\scriptsize,inner sep=0pt] at (14.4,-1.1) {$60^\circ$};
		\fill[normalcolor] (0,0) circle[radius=1.4pt];
		\filldraw[draw=white,fill=pointcolor,line width=.5pt]
		(61.848,-35.708) circle[radius=2.25pt] node[below=4pt,text=black] {$\Gamma(0)$};
		\draw[thin,black!65] (15.186,8.768) -- (23,24);
		\node at (27,31) {$\Gamma(d)$};
		\filldraw[draw=white,fill=pointcolor,line width=.5pt]
		(15.186,8.768) circle[radius=2.25pt];
	\end{tikzpicture}
\end{wrapfigure}

Let $d = \pi/(2\nu)$ and $\Gamma(\ell)$ be the curve with curvature and torsion given by
(\ref{eq:kappa-tau2}). Define the principal normal line of $\Gamma$ at $\ell$:
\begingroup
\let\fullwidthdisplay\relax
\begin{align*}
	\mathcal N_\ell \coloneqq \{\Gamma(\ell) + \lambda \bm n(\ell) : \lambda \in \R\}
\end{align*}
\endgroup
and let $R_\ell$ be the $180$ degree
rotation around $\mathcal N_\ell$. By (\ref{eq:kappa-tau2}), $\kappa$ and $\tau$ are even around $\ell = 0$ and $\ell = d$,
so $R_0$ and $R_d$ map $\Gamma$ to itself. $R_0$ maps the point at $\ell$ to $-\ell$ and $R_d$
maps the point at $\ell$ to $2d - \ell$. Thus $R_dR_0$ advances a point along $\Gamma$ by distance
$2d$.

It turns out there exist $A, \nu$ such that $\mathcal N_0$ and $\mathcal N_d$ intersect
at an angle $\pi/3$. In this case, $R_d R_0$ is a rotation by $2\pi/3$ about the line which
passes through the intersection of $\mathcal N_0, \mathcal N_d$ and is perpendicular
to both lines. After three applications of $R_d R_0$ a point returns to where it started,
which shows that the axis closes and its length is $L = 3 \cdot 2d = 3\pi/\nu$.

The equations for $\mathcal N_0$ and $\mathcal N_d$ intersecting at angle $\pi/3$ are
\begin{align*}
	(\Gamma(d) - \Gamma(0)) \cdot (\bm n (0) \times \bm n(d)) = 0, \qquad
	\bm n(0) \cdot \bm n(d) = -1/2 \,.
\end{align*}
They can be solved by Newton's method for $A$ and $\nu$. There are multiple solutions. Our
example uses $A \approx 1.9707331745488725$ and $\nu \approx 0.8218172003859264$.

The principal normal winds $3$ times counterclockwise around $\Gamma$,
so $N = -3$, and $\iota(0) = N + \nu L/2\pi = -3/2$.

\emph{The position function.}
We write the position function in the form
\begin{align}
	\pt(\ell, r, \qsang) = \Gamma(\ell) + \frac{X\bm n+Y\bm b}{\kappa}+Z\bm t+O(r^4)\,.
	\label{eq:pos-order-3}
\end{align}
Let $u = r \cos \qsang$, $v = r \sin \qsang$, $u_3 = r^3 \cos(3\qsang)$, $v_3 = r^3 \sin(3\qsang)$.
We introduce the shorthands
\begin{align*}
	m=\frac{\kappa\kappa'}{\nu}=-\sqrt{A^2-1}\sin(2\nu\ell),\qquad
	J=A\nu^2,\qquad
	D=\nu^2/A \,.
\end{align*}
With $w = u + (v^2 - u^2)/4$ and $H = mu_3 + \kappa^2v_3$, the coefficients in (\ref{eq:pos-order-3})
are
\begin{align*}
	X & =w+X_3,\qquad Y=mw+\kappa^2(v-uv/2)+Y_3,\qquad Z = \frac{\nu}{12}(H+4Av^3) \,,
\end{align*}
where
\begin{align*}
	48X_3 & =4\nu^2(\kappa^2 u_3-mv_3)+(2-4J)u_3-3(3J+4-2D)r^2u \,, \\
	48Y_3 & =4\nu^2v_3+4(2-D)H+3(J+2-2D)r^2(mu+\kappa^2 v) \,.
\end{align*}

The field strength, rotational transform and pressure are
\begin{gather*}
	|\B| = 1 + u + \frac{u^2} 2 + \frac{1 + J} 4 r^2 + \frac{u^3} 6
	+ \frac{2 - 3J + 2D} {16} r^2 u + O(r^4) \,, \\
	\iota = -3/2 + 3r^2 / 8 + O(r^4), \qquad
	p = p_0 - J r^2 / 4 + O(r^4) \,.
\end{gather*}
The magnetic field is defined as
\begin{align*}
	\vf \coloneqq \paren*{
		\del_\ell + \frac{2\pi}L(\iota(r) - N) \del_\alpha
	} \pt, \qquad
	\B \coloneqq \frac{|\B|}{|\vf|} \vf \,.
\end{align*}
With these definitions, $\B$ is quasisymmetric to third order and satisfies (\ref{eq:mhd})
to third order.

Checking that $\vartheta, \varphi$ are Boozer angles through third order, i.e.\
that $\B \cdot d\pt = I\,d\vartheta + G\,d\varphi + K\,d\psi$ and that the Jacobian is
$(G + \iota I)/|\B|^2$, also requires the quartic term of $\pt$. It is not unique and the
code at \href{https://github.com/finn-rudolph/third-order-qs-example}{\nolinkurl{github.com/finn-rudolph/third-order-qs-example}} constructs one possible
choice.

\end{document}